\documentclass[11pt]{amsart}
\usepackage[margin=1.1in]{geometry}
\usepackage{lmodern,amssymb,microtype,booktabs,enumitem}
\usepackage[colorlinks=true,allcolors=blue]{hyperref}
\newtheorem{theorem}{Theorem}[section]
\newtheorem{lemma}[theorem]{Lemma}
\newtheorem{proposition}[theorem]{Proposition}
\newtheorem{corollary}[theorem]{Corollary}
\theoremstyle{definition}
\newtheorem{definition}[theorem]{Definition}
\theoremstyle{remark}
\newtheorem{remark}[theorem]{Remark}
\DeclareMathOperator{\per}{per}\DeclareMathOperator{\haf}{haf}\DeclareMathOperator{\tr}{tr}
\DeclareMathOperator{\capa}{cap}
\newcommand{\E}{\mathbb E}\newcommand{\Prob}{\mathbb P}
\newcommand{\one}{\mathbf 1}
\title[Permanents, hafnians and degree sequences]{A sharp inequality between permanents and hafnians, and graphs with a given degree sequence}
\author{Behzad Mehrdad}
\email{behzad.mehrdad86@gmail.com}
\date{December 30, 2026}
\begin{document}
\begin{abstract}
Let $A$ be a symmetric matrix of size $2M$ with nonnegative entries and exactly one positive eigenvalue. We prove the sharp inequality
\[
\binom{2M}{M}\per A\ \le\ 4^M\,(\haf A)^2 ,
\]
with equality, when $\per A>0$, only for matrices of rank one. The proof expands both sides in the same nonnegative quantities, the signed principal minors of $A$. By a different argument, counting sequences of non-crossing paths, we prove the same inequality for symmetric matrices that become totally nonnegative when the order of their columns is reversed, such as $(\operatorname{sech}^2(s_i+s_j))$ with $s_1\le s_2\le\cdots$. Consequences include van der Waerden type lower bounds for hafnians, sharp both at the all-ones matrix and, through a Hadamard inequality for Lorentzian matrices, at the matrix $J-I$ of the complete graph, a fully polynomial randomized approximation scheme for the hafnian on both classes, and a deterministic approximation within a factor $2^{M/4}$ times a polynomial in $M$. The inequality is motivated by the comparison of the number $G(d)$ of simple graphs with degree sequence $d$ and the number $D(d)$ of loopless digraphs with in- and out-degree sequence $d$. With $M=\frac12\sum d_v$, we deduce $D\le 4^M\binom{2M}{M}^{-1}G^2$ in the model of loopless multigraphs, for every $d$, and $D\le C\sqrt M\,G^2$ for simple graphs whenever $\sum d_v^2=O(M)$. For simple graphs we also show that the general case reduces to strictly graphical $d$, express $G(d)^2/D(d)$ as a parity probability, and prove an averaged inequality for every $d$ with even sum.
\end{abstract}
\maketitle

\section{Introduction}
\subsection{Permanents and hafnians}
For a symmetric matrix $A$ of size $2M$ let $\haf A=\sum\prod A_{ij}$, where the sum is over perfect matchings of $\{1,\dots,2M\}$ and the product over the pairs $ij$ of the matching. If $A$ has nonnegative entries then $(\haf A)^2\le\per A$, because $(\haf A)^2$ is the weight of the permutations all of whose cycles are even \cite{KCD}. There is no reverse inequality for general $A$: for the adjacency matrix of two disjoint triangles, $\per A=4$ and $\haf A=0$. We prove a sharp reverse inequality under a condition on the signature.
\begin{definition}
A real symmetric matrix is \emph{Lorentzian} if its entries are nonnegative and it has exactly one positive eigenvalue.
\end{definition}
\begin{theorem}\label{thm:main}
Let $M\ge1$ and let $A$ be Lorentzian of size $2M$. Then
\[
\binom{2M}M\per A\ \le\ 4^M(\haf A)^2 .
\]
If $\per A>0$, equality holds if and only if $A$ has rank one.
\end{theorem}
We write
\[
c_M=\frac{4^M}{\binom{2M}{M}},\qquad\text{so that}\qquad \sqrt{\pi M}\le c_M\le\sqrt{\pi(M+\tfrac12)} ,
\]
and the theorem says $\per A\le c_M(\haf A)^2$. For the all-ones matrix $J$ it is the identity $\binom{2M}M(2M)!=4^M((2M-1)!!)^2$. The number $1/c_M$ is the probability that a random subset of $\{1,\dots,2M\}$ has exactly $M$ elements; Proposition~\ref{prop:trace} makes this precise for general $A$. For $M=1$ the theorem says that a $2\times2$ Lorentzian matrix has nonpositive determinant.

The sum of $\prod_iA_{i\pi(i)}$ over all permutations $\pi$ of $\{1,\dots,2M\}$ whose cycles are all even is $(\haf A)^2$. Let $\operatorname{odd}(A)$ be the sum over the permutations whose cycles are all odd. The same method gives the following.
\begin{theorem}\label{thm:odd}
If $A$ is Lorentzian of size $2M$, then $\operatorname{odd}(A)\le(\haf A)^2$.
\end{theorem}
For Lorentzian matrices of rank at most $2$ we obtain the sharp constant, $\operatorname{odd}(A)\le\per A/c_M$ (Proposition~\ref{prop:rank2odd}); since $\per A/c_M\le(\haf A)^2$, this is stronger.

The same inequality holds for a second class of matrices, which can have many positive eigenvalues. Let $W$ be the permutation matrix that reverses the order of $1,\dots,2M$. A matrix is totally nonnegative if all its minors are nonnegative.
\begin{theorem}\label{thm:tnn}
Let $A$ be a symmetric matrix of size $2M$ such that $AW$ is totally nonnegative. Then $\per A\le c_M(\haf A)^2$. In particular, this holds for $A_{ij}=\operatorname{sech}^2(s_i+s_j)$ with $s_1,\dots,s_{2M}$ real, with or without the diagonal entries replaced by $0$.
\end{theorem}
The second example arises in the maximum entropy model for graphs with a strictly graphical degree sequence $d$ (see below): there the edges are independent and the edge $uv$ has variance $\frac14\operatorname{sech}^2(\frac{\beta_u+\beta_v}2)$ for some real $\beta_v$. We do not use this connection here.

Both theorems have a probabilistic meaning. Choose a random permutation $\pi$ of $\{1,\dots,2M\}$ with probability proportional to $\prod_iA_{i\pi(i)}$. Since $(\haf A)^2$ is the weight of the permutations whose cycles are all even, Theorems~\ref{thm:main} and~\ref{thm:tnn} say that the probability that all cycles of $\pi$ are even is at least $\binom{2M}M4^{-M}$, which is that probability for a uniformly random permutation of $2M$ elements. In fact, the number of odd cycles of $\pi$ is distributed as a mixture of the numbers of odd cycles of uniform random permutations of $2k$ elements, $0\le k\le M$ (Theorem~\ref{thm:mix}). In particular the expected number of odd cycles of $\pi$ is at most $1+\frac13+\dots+\frac1{2M-1}$. These statements come from an integral representation: $(\haf A)^2$ is the average over the unit circle of a polynomial $F_A(\cos\theta)$ with nonnegative coefficients whose maximum is $\per A$ (Proposition~\ref{prop:beta}). Finally, $(\haf A)^2$ and $\per A$ are the hafnians of the two double covers of the weighted graph, the trivial one and the bipartite one, and Theorem~\ref{thm:main} extends to the whole family of covers between them (Theorem~\ref{thm:covers}): if each cycle of $\pi$ is coloured red with probability $\frac12$ and $Y$ is the number of elements on red cycles, then $\E\,r^Y$ is at least its value for uniform permutations for every $-1\le r\le1$; the case $r=-1$ is Theorem~\ref{thm:main}.

\subsection{Graphs with a given degree sequence}
For $d\in\mathbb Z_{\ge0}^n$ put $M=\frac12\sum_vd_v$. Let $G(d)$ be the number of simple graphs on $[n]$ with degree sequence $d$, and $D(d)$ the number of loopless digraphs, without repeated arcs but with $2$-cycles allowed, whose in-degree and out-degree at $v$ both equal $d_v$. In \cite{M1} it was conjectured that $G(d)\ge\sqrt{D(d)}\exp(-Cn\log(2+M/n))$ for every graphical $d$ (that is, $G(d)>0$) with positive entries, and this was proved by Li \cite{Li}, in the form
\begin{equation}\label{eq:Li}
D(d)\le3^n\,G(d)^2\prod_v\max\{1,d_v\} .
\end{equation}
The sharp form mentioned in \cite{M1} is $D(d)\le C\sqrt M\,G(d)^2$ with an absolute constant $C$. For $d=(1,\dots,1)$ one has $D(d)=\per(J-I)$ and $G(d)=\haf(J-I)$, where $I$ is the identity matrix, and $J-I$ is Lorentzian; this is the link with Theorem~\ref{thm:main}.

For loopless multigraphs with edge multiplicities $m_{uv}$, and loopless multidigraphs with arc multiplicities $m_{uv}$, put
\[
G^*(d)=\sum\prod_{u<v}\frac1{m_{uv}!},\qquad D^*(d)=\sum\prod_{u\ne v}\frac1{m_{uv}!},
\]
the sums being over those with all degrees, respectively all in- and out-degrees, equal to $d_v$.
\begin{corollary}\label{cor:multi}
For every $d$ with $M$ a positive integer, $D^*(d)\le c_M\,G^*(d)^2$.
\end{corollary}
\begin{theorem}\label{thm:second}
For every $K$ there is $C_K$ such that $D(d)\le C_K\sqrt M\,G(d)^2$ for every graphical $d$ with $M\ge1$ and $\sum_vd_v^2\le KM$. The same holds with $M$ replaced by $M'=\binom n2-M$ if $M'\ge1$ and $\sum_v(n-1-d_v)^2\le KM'$.
\end{theorem}
Call $d$ \emph{strictly graphical} if $\sum_vd_v$ is even and
\begin{equation}\label{eq:EG}
\sum_{v\in S}d_v-\sum_{v\in T}d_v<|S|\,(n-1-|T|)
\end{equation}
for all disjoint $S,T\subseteq[n]$, not both empty. With $\le$ in place of $<$ these are the Erd\H os--Gallai inequalities, which hold for every graphical $d$. Proposition~\ref{prop:strict} shows that $D(d)/G(d)^2$ does not change when a tight inequality is used to split off $S$ and $T$. So in studying the sharp form one may always assume that $d$ is strictly graphical, and Theorem~\ref{thm:second} applies as soon as its hypothesis holds for the strictly graphical sequence that remains.

The hypothesis of Theorem~\ref{thm:second} allows maximum degree up to $\sqrt{KM}$. It complements \cite[Theorem 7.1]{M1}, which gives $D(d)\sim e^{-1}\sqrt{\pi M}\,G(d)^2$ when $M\to\infty$ and $\max d_v=o(M^{1/4})$, with no condition on the second moment; neither range contains the other.

Two further results need no condition on the second moment. Theorem~\ref{thm:parity} is an exact formula for $G(d)^2/D(d)$ as the probability that all closed trails in a random decomposition of a random digraph have even length. Theorem~\ref{thm:avg} says that $\sum_eD(d+e,d-e)\le2\sqrt M\sum_eG(d+e)G(d-e)$, when $M$ is a positive integer, the sums being over integer vectors $e$ with $\sum_ve_v=0$.

\subsection{Related work}
Limits of uniformly random graphs with a given degree sequence are studied in \cite{M1}, and sparse graph limits in \cite{M2}. The generating functions used below are classical: the permanent is a coefficient of $\det(I-XA)^{-1}$ by MacMahon's master theorem \cite{MM}, and powers $\det(I-XA)^{-\alpha}$ generate the $\alpha$-permanents of Vere-Jones \cite{VJ}. That $(\haf A)^2$ is the sum over permutations with only even cycles is also known; see \cite{KCD}. The sign of the principal minors of a Lorentzian matrix (Lemma~\ref{lem:sign}) is standard and is used, for instance, in \cite{CQ}. We have not found Theorems~\ref{thm:main}, \ref{thm:odd} and~\ref{thm:tnn} in the literature. For even graphs, Csikv\'ari and Imolay \cite{CI} compare Eulerian orientations with balanced two-colourings of the edges, and their inequality implies $D(d)\ge G(d)^2$.

\section{Proof of the main theorem}
Let $A$ be a real symmetric matrix with rows and columns indexed by $V$, where $|V|=2M$. Let $x=(x_i)_{i\in V}$ be commuting variables, $X=\mathrm{diag}(x)$ and $x^S=\prod_{i\in S}x_i$. For $S\subseteq V$ let $A_S$ be the principal submatrix on $S$. For a formal power series $f$ let $[x^V]f$ be the coefficient of $x^V$.
\begin{lemma}\label{lem:gf}
$\per A=[x^V]\det(I-XA)^{-1}$ and $(\haf A)^2=[x^V]\big(\det(I-XA)\det(I+XA)\big)^{-1/2}$. Moreover
\[
\operatorname{odd}(A)=[x^V]\big(\det(I+XA)/\det(I-XA)\big)^{1/2}.
\]
\end{lemma}
\begin{proof}
We have $\det(I-XA)^{-1}=\exp\sum_{k\ge1}\frac1k\tr(XA)^k$. For $|S|=k$ the coefficient of $x^S$ in $\frac1k\tr(XA)^k$ is the sum of $\prod_{i\in S}A_{i\pi(i)}$ over the cyclic permutations $\pi$ of $S$, since each of them arises from $k$ starting points. Expanding the exponential, the coefficient of $x^V$ is the sum over all permutations of $V$, decomposed into cycles, which is $\per A$. The second and third series are $\exp\sum_{k\text{ even}}\frac1k\tr(XA)^k$ and $\exp\sum_{k\text{ odd}}\frac1k\tr(XA)^k$, so their coefficients of $x^V$ are the sums over permutations with only even, respectively only odd, cycles. Finally, superposing two perfect matchings gives cycles of even length, and each cycle of length at least $4$ arises in two ways, corresponding to its two directions; so the sum over permutations with only even cycles is $(\haf A)^2$.
\end{proof}
For $\emptyset\ne S\subseteq V$ put
\[
\delta_S=(-1)^{|S|-1}\det A_S,\qquad u=\sum_{|S|\text{ odd}}\delta_Sx^S,\qquad v=\sum_{\substack{S\neq\emptyset\\|S|\text{ even}}}\delta_Sx^S .
\]
\begin{lemma}\label{lem:sign}
If $A$ is Lorentzian, then $\delta_S\ge0$ for all nonempty $S\subseteq V$.
\end{lemma}
\begin{proof}
By interlacing, $A_S$ has at most one positive eigenvalue. If it has exactly one, the other $|S|-1$ are nonpositive, and $(-1)^{|S|-1}\det A_S\ge0$. If it has none, then $A_S=0$, because the spectral radius of a matrix with nonnegative entries is an eigenvalue; so $\det A_S=0$.
\end{proof}
\begin{proof}[Proof of Theorem~\ref{thm:main}]
Expanding determinants in principal minors,
\[
\det(I-XA)=\sum_S(-1)^{|S|}\det(A_S)\,x^S=1-u-v,\qquad\det(I+XA)=\sum_S\det(A_S)\,x^S=1+u-v .
\]
By Lemma~\ref{lem:gf},
\begin{align*}
\per A&=[x^V]\frac1{(1-v)-u}=[x^V]\sum_{j\ge0}\frac{u^j}{(1-v)^{j+1}},\\
(\haf A)^2&=[x^V]\frac1{\sqrt{(1-v)^2-u^2}}=[x^V]\sum_{k\ge0}\frac{\binom{2k}k}{4^k}\,\frac{u^{2k}}{(1-v)^{2k+1}} .
\end{align*}
Every monomial of $u$ has odd degree, every monomial of $v$ has even degree, and $|V|=2M$ is even. So only even $j=2k$ contribute to the first sum, and as every monomial of $u$ has degree at least $1$, only $k\le M$ contribute to either. With $U_k=[x^V]\,u^{2k}(1-v)^{-2k-1}$ we obtain
\begin{equation}\label{eq:two}
\per A=\sum_{k=0}^MU_k,\qquad(\haf A)^2=\sum_{k=0}^M\frac{\binom{2k}k}{4^k}\,U_k .
\end{equation}
These identities hold for every symmetric $A$. If $A$ is Lorentzian, then $u$ and $v$ have nonnegative coefficients by Lemma~\ref{lem:sign}, so $U_k\ge0$. The sequence $\binom{2k}k4^{-k}$ is strictly decreasing in $k$, hence is at least $\binom{2M}M4^{-M}$ for $k\le M$, and the inequality follows from \eqref{eq:two}.

If equality holds, then $U_k=0$ for $k<M$. Assume also $\per A>0$. Then $\per A=U_M=(2M)!\prod_iA_{ii}$, so all $A_{ii}>0$. For $i\ne j$, $U_{M-1}$ contains a positive multiple of $\delta_{\{i,j\}}\prod_{l\ne i,j}A_{ll}$, together with other nonnegative terms, so $\delta_{\{i,j\}}=A_{ij}^2-A_{ii}A_{jj}=0$. Thus $A_{ij}=\sqrt{A_{ii}A_{jj}}$ for all $i,j$, and $A$ has rank one. Conversely, if $A$ has rank one, all $\delta_S$ with $|S|\ge2$ vanish, so $U_k=0$ for $k<M$ and equality holds.
\end{proof}
\begin{proof}[Proof of Theorem~\ref{thm:odd}]
Since $\big(\frac{1+u-v}{1-u-v}\big)^{1/2}=(1+u-v)\big((1-v)^2-u^2\big)^{-1/2}$ and the last factor has only monomials of even degree, Lemma~\ref{lem:gf} gives
\[
\operatorname{odd}(A)=(\haf A)^2-[x^V]\,v\,\big((1-v)^2-u^2\big)^{-1/2}
=(\haf A)^2+\sum_{\substack{S\ne\emptyset\\|S|\text{ even}}}\det(A_S)\,(\haf A_{V\setminus S})^2 ,
\]
where $\haf$ of the empty matrix is $1$. For Lorentzian $A$ every term of the last sum is at most $0$ by Lemma~\ref{lem:sign}.
\end{proof}
\begin{remark}
Nonnegativity of the entries of $A$ was used only to obtain $\delta_S\ge0$ and in the discussion of equality. The inequality holds for every symmetric matrix of size $2M$ all of whose nonempty principal minors satisfy $(-1)^{|S|-1}\det A_S\ge0$.
\end{remark}
The next formulas, valid for every symmetric matrix, explain the binomial coefficient and the power of $4$ in Theorem~\ref{thm:main} by counting subsets.
\begin{proposition}\label{prop:trace}
Let $A$ be symmetric of size $2M$. For $M$-subsets $S,T$ of $\{1,\dots,2M\}$ let $K(S,T)=\per A[S,T^c]$, where $A[S,T^c]$ is the submatrix with rows $S$ and columns $T^c$. Then
\[
\tr K=2^M\haf A,\qquad \tr K^2=\binom{2M}M\per A .
\]
\end{proposition}
\begin{proof}
$\per A[S,S^c]$ is the weighted number of perfect matchings in which every edge joins $S$ to $S^c$, and each perfect matching has this property for exactly $2^M$ sets $S$. For the second formula, $K(T,S)=\per A[T,S^c]=\per A[S^c,T]$ by symmetry. So $K(S,T)K(T,S)$ is the weighted number of permutations $\pi$ with $\pi(S)=T^c$ and $\pi(S^c)=T$. For fixed $S$, summing over $T$ gives $\per A$.
\end{proof}
Hence Theorem~\ref{thm:main} says that $\tr K^2\le(\tr K)^2$. The matrix $K$ is in general not symmetric, and it can have nonreal eigenvalues.

\section{Totally nonnegative matrices}
Let $V=\{1,\dots,2M\}$ and let $A$ be a symmetric matrix such that $B=AW$ is totally nonnegative. For $S\subseteq V$ let $W(S)=\{2M+1-i:i\in S\}$, and let $\Delta_S\ge0$ be the minor of $B$ with rows $S$ and columns $W(S)$. Since $A_S$ arises from this submatrix by reversing the order of the columns, $\det A_S=(-1)^{m(m-1)/2}\Delta_S$ for $|S|=m$. With $u,v$ as in the previous section and $\Delta_m=\sum_{|S|=m}\Delta_Sx^S$,
\[
1-v=1-\Delta_2+\Delta_4-\Delta_6+\cdots,\qquad u=\Delta_1-\Delta_3+\Delta_5-\cdots .
\]
\begin{proposition}\label{prop:paths}
For every $S\subseteq V$ the coefficients of $x^S$ in $g=\dfrac1{1-v}$ and in $t=\dfrac u{1-v}$ are nonnegative.
\end{proposition}
\begin{proof}
Every totally nonnegative matrix is the path matrix of a planar network \cite{Br}: there is a planar acyclic directed graph with nonnegative edge weights, with sources $1,\dots,2M$ on its left side and sinks $1,\dots,2M$ on its right side, both numbered from bottom to top, such that $B_{ij}$ is the sum of the weights of the paths from source $i$ to sink $j$. By the Lindstr\"om--Gessel--Viennot lemma \cite{Lin,GV}, $\Delta_S$ is the sum of the weights of the families of pairwise vertex-disjoint paths that join the sources $S$ to the sinks $W(S)$. In such a family, if $S=\{s_1<\dots<s_m\}$, the path from $s_a$ ends at $W(s_{m+1-a})$, because the paths do not cross.

Let $m=2j$. Then the family splits into the $j$ pairs $Q_a$, where $Q_a$ consists of the paths starting at the $a$-th pair of indices $\{s_{j+1-a},s_{j+a}\}$, counted from the middle outwards. Each $Q_a$ is itself a disjoint family joining this pair $S_a$ of sources to the sinks $W(S_a)$. For two such pairs $Q,Q'$ of paths write $Q\prec Q'$ if the lower path of $Q'$ is disjoint from and below the lower path of $Q$, and the upper path of $Q'$ is disjoint from and above the upper path of $Q$. The relation of being disjoint and below is transitive for paths from left to right in a planar network. Therefore a sequence $(Q_1,\dots,Q_j)$ of pairs comes from a vertex-disjoint family as above if and only if $Q_1\prec Q_2\prec\dots\prec Q_j$, and the family determines the sequence.

For $|S|=2N$, expanding $g=\sum_{r\ge0}(\Delta_2-\Delta_4+\cdots)^r$, the coefficient of $x^S$ is the sum of $\prod_i(-1)^{|T_i|/2-1}\Delta_{T_i}$ over ordered partitions $(T_1,\dots,T_r)$ of $S$ into nonempty blocks of even size. Split each family as above, and list the resulting pairs block by block. This gives a sequence $(Q_1,\dots,Q_N)$ whose index pairs partition $S$. A given sequence arises once for every set of positions $i\in\{1,\dots,N-1\}$ at which $Q_i$ and $Q_{i+1}$ are put in the same block, where $Q_i\prec Q_{i+1}$ is required at the chosen positions, and it arises with sign $(-1)^{\#\text{chosen positions}}$. The sum of the signs is $1$ if $Q_i\prec Q_{i+1}$ holds for no $i$, and $0$ otherwise. So the coefficient is the sum of the weights of the sequences $(Q_1,\dots,Q_N)$ in which no two consecutive pairs satisfy $Q_i\prec Q_{i+1}$, and it is nonnegative.

For $t$ the argument is the same. A disjoint family for $|S|=2j+1$ consists of a middle path $Q_0$, from $s_{j+1}$ to $W(s_{j+1})$, and pairs $Q_1\prec\dots\prec Q_j$ around it. Write $Q_0\prec Q_1$ if the lower path of $Q_1$ is disjoint from and below $Q_0$ and its upper path is disjoint from and above $Q_0$. In $t=u\cdot g$ the first block is odd and carries the sign $(-1)^j$. So the coefficient of $x^S$ is the sum of the weights of the sequences $(Q_0,Q_1,\dots,Q_N)$, with $Q_0$ a single path and all other $Q_i$ pairs, in which $Q_i\prec Q_{i+1}$ holds for no $i\ge0$.
\end{proof}
\begin{proof}[Proof of Theorem~\ref{thm:tnn}]
The identities \eqref{eq:two} hold for every symmetric $A$, with $U_k=[x^V]\,u^{2k}(1-v)^{-2k-1}=[x^V]\,t^{2k}g$. Since $x^V$ is squarefree, only squarefree monomials of $t$ and $g$ contribute, and their coefficients are nonnegative by Proposition~\ref{prop:paths}. So $U_k\ge0$, and the inequality follows as in the proof of Theorem~\ref{thm:main}.

Now let $A_{ij}=\operatorname{sech}^2(s_i+s_j)$. Permuting the indices, we may assume $s_1\le\dots\le s_{2M}$. Put $t_j=-s_{2M+1-j}$, so that $t_1\le\dots\le t_{2M}$ and $(AW)_{ij}=\operatorname{sech}^2(s_i-t_j)=4X_iY_j(X_i+Y_j)^{-2}$ with $X_i=e^{2s_i}$ and $Y_j=e^{2t_j}$. By the identities of Borchardt and Cauchy, a minor of $\big((X_i+Y_j)^{-2}\big)$ is the product of the permanent and the determinant of the corresponding submatrix of $\big((X_i+Y_j)^{-1}\big)$, and
\[
\det\Big(\frac1{X_i+Y_j}\Big)=\frac{\prod_{i<j}(X_j-X_i)(Y_j-Y_i)}{\prod_{i,j}(X_i+Y_j)}\ge0 .
\]
So $AW$ is totally nonnegative. Replacing the diagonal of $A$ by $0$ does not change $\haf A$ and does not increase $\per A$.
\end{proof}

\section{Cycle statistics}\label{sec:cyc}
Let $A$ be symmetric, indexed by $V$ with $|V|=2M$, and let $X$, $u$, $v$ be as in Section~2. For a permutation $\pi$ of $V$ let $w(\pi)=\prod_iA_{i\pi(i)}$, and let $e(\pi)$ and $o(\pi)$ be the numbers of its even and of its odd cycles. Put
\[
a=\det(I-XA)^{-1/2},\qquad b=\det(I+XA)^{-1/2}.
\]
\begin{proposition}\label{prop:ab}
For all real $\alpha,\beta$,
\[
[x^V]\,a^\alpha b^\beta=\sum_\pi\Big(\frac{\alpha+\beta}2\Big)^{e(\pi)}\Big(\frac{\alpha-\beta}2\Big)^{o(\pi)}w(\pi).
\]
\end{proposition}
\begin{proof}
We have $\log a=\frac12\sum_{k\ge1}\frac1k\tr(XA)^k$ and $\log b=\frac12\sum_{k\ge1}\frac{(-1)^k}k\tr(XA)^k$. So $\log(a^\alpha b^\beta)=\sum_k\frac{\omega_k}k\tr(XA)^k$ with $\omega_k=\frac12(\alpha+(-1)^k\beta)$, and as in the proof of Lemma~\ref{lem:gf} every cycle of length $k$ receives the weight $\omega_k$.
\end{proof}
Thus $[x^V]a^2=\per A$, $[x^V]ab=(\haf A)^2$, $[x^V](a/b)=\operatorname{odd}(A)$, and $[x^V]b^2=\per A$, the last because $o(\pi)$ is even. Put $g=(1-v)^{-1}$ and $y=u/(1-v)$. Then $1\mp u-v=(1-v)(1\mp y)$, so
\[
a=\sqrt g\,(1-y)^{-1/2},\qquad b=\sqrt g\,(1+y)^{-1/2}.
\]
Consider the products of degree two in $a$ and $b$,
\[
\Theta_A(z)=[x^V]\,a^{1+z}b^{1-z}=\sum_\pi z^{o(\pi)}w(\pi),
\]
so that $\Theta_A(\pm1)=\per A$ and $\Theta_A(0)=(\haf A)^2$. Since $a^{1+z}b^{1-z}=g\,(1-y)^{-(1+z)/2}(1+y)^{-(1-z)/2}$ and only even powers of $y$ contribute to $[x^V]$,
\begin{equation}\label{eq:theta}
\Theta_A(z)=\sum_{k=0}^MU_k\,q_k(z),\qquad q_k(z)=[y^{2k}]\,(1-y)^{-(1+z)/2}(1+y)^{-(1-z)/2},
\end{equation}
where $U_k=[x^V]\,g\,y^{2k}$ are the numbers of \eqref{eq:two}. The factor $g$ is the same along the whole line, so one family of numbers $U_k$ serves for every $z$.
\begin{proposition}\label{prop:qk}
$q_k(z)=\mathbb E\,z^{o(\sigma_{2k})}$, where $\sigma_{2k}$ is a uniformly random permutation of $2k$ elements.
\end{proposition}
\begin{proof}
By the exponential formula, $\sum_{n\ge0}\frac{t^n}{n!}\sum_{\sigma\in S_n}z^{o(\sigma)}=\exp\big(z\sum_{j\text{ odd}}\frac{t^j}j+\sum_{j\text{ even}}\frac{t^j}j\big)=(1+t)^{(z-1)/2}(1-t)^{-(z+1)/2}$.
\end{proof}
\begin{theorem}\label{thm:mix}
Let $A$ be Lorentzian, or symmetric with $AW$ totally nonnegative, of size $2M$, with $\per A>0$. Let $\pi$ be the random permutation with $\Prob(\pi)=w(\pi)/\per A$. Then the law of $o(\pi)$ is the mixture, with weights $U_k/\per A\ge0$, of the laws of $o(\sigma_{2k})$, $0\le k\le M$. Consequently:
\begin{enumerate}
\item the probability that all cycles are even satisfies
\[
\Prob\big(o(\pi)=0\big)=\frac{(\haf A)^2}{\per A}\ \ge\ \Prob\big(o(\sigma_{2M})=0\big)=\binom{2M}M4^{-M};
\]
\item for every $m\ge1$, $\mathbb E\binom{o(\pi)}m\le\mathbb E\binom{o(\sigma_{2M})}m$; for $m=1$ this says $\mathbb E\,o(\pi)\le\sum_{j=1}^M\frac1{2j-1}$.
\end{enumerate}
\end{theorem}
\begin{proof}
In both cases $A$ has nonnegative entries, so $\Prob$ is a probability measure, and $U_k\ge0$ by the proofs of Theorems~\ref{thm:main} and~\ref{thm:tnn}. As $\sum_kU_k=\Theta_A(1)=\per A$, the first statement follows from \eqref{eq:theta} and Proposition~\ref{prop:qk}. For (1), $q_k(0)=\binom{2k}k4^{-k}$ decreases in $k$. For (2), $\mathbb E\binom{o(\sigma_n)}m=\frac1{m!}\frac{d^m}{dz^m}\mathbb Ez^{o(\sigma_n)}\big|_{z=1}$, and differentiating the generating function in the proof of Proposition~\ref{prop:qk} gives
\[
\sum_nt^n\,\mathbb E\binom{o(\sigma_n)}m=\frac1{1-t}\cdot\frac{\operatorname{artanh}(t)^m}{m!}.
\]
The coefficients of $\operatorname{artanh}(t)^m$ are nonnegative, so the left side is nondecreasing in $n$, and the mixture is dominated by its component $k=M$.
\end{proof}
The bound in (1) can also be expressed through the mean number of odd cycles, as for a Poisson variable.
\begin{corollary}\label{cor:poisson}
For $A$ and $\pi$ as in Theorem~\ref{thm:mix},
\[
\frac{(\haf A)^2}{\per A}=\Prob\big(o(\pi)=0\big)\ \ge\ \exp\big(-\mathbb E\,o(\pi)\big).
\]
\end{corollary}
\begin{proof}
For a uniformly random permutation $\sigma_{2k}$ we have $\Prob(o(\sigma_{2k})=0)=\binom{2k}k4^{-k}=\prod_{j=1}^k\big(1-\frac1{2j}\big)$ and $\mathbb E\,o(\sigma_{2k})=\sum_{j=1}^k\frac1{2j-1}$, by Proposition~\ref{prop:qk} or by the generating function in the proof of Theorem~\ref{thm:mix}. Since $\log(1-x)\ge-x/(1-x)$ for $0\le x<1$, we get $\log(1-\frac1{2j})\ge-\frac1{2j-1}$, so $\Prob(o(\sigma_{2k})=0)\ge\exp(-\mathbb E\,o(\sigma_{2k}))$ for every $k\ge0$. By Theorem~\ref{thm:mix}, with $w_k=U_k/\per A$ and by the convexity of the exponential,
\[
\Prob\big(o(\pi)=0\big)=\sum_kw_k\Prob\big(o(\sigma_{2k})=0\big)\ge\sum_kw_ke^{-\mathbb E\,o(\sigma_{2k})}\ge e^{-\sum_kw_k\mathbb E\,o(\sigma_{2k})}=e^{-\mathbb E\,o(\pi)}.\qedhere
\]
\end{proof}
Together with $\mathbb E\,o(\pi)\le\sum_{j\le M}\frac1{2j-1}\le1+\frac12\log M$ from (2), this gives $(\haf A)^2\ge\per A/(e\sqrt M)$, a weaker form of Theorems~\ref{thm:main} and~\ref{thm:tnn}. The point of Corollary~\ref{cor:poisson} is that it splits the inequality into a bound on a mean and a Poisson-type lower bound, a form that makes sense beyond matrices.

\subsection*{An integral representation}
The polynomials $q_k$ are moments of beta distributions. This writes the whole family $\Theta_A(z)$ as averages of one polynomial.
\begin{proposition}\label{prop:beta}
For $-1<z<1$ let
\[
\rho_z(t)=\frac{\cos(\pi z/2)}{\pi}\,(1+t)^{(z-1)/2}(1-t)^{-(z+1)/2},\qquad -1<t<1,
\]
a probability density. Then $q_k(z)=\int_{-1}^1t^{2k}\rho_z(t)\,dt$. Consequently, with
\[
F_A(t)=\sum_{k=0}^MU_kt^{2k}=[x^V]\Big(\frac{1+t}2\det(I-XA)+\frac{1-t}2\det(I+XA)\Big)^{-1},
\]
we have $\Theta_A(z)=\int_{-1}^1F_A(t)\rho_z(t)\,dt$ for $-1<z<1$, and $\per A=F_A(\pm1)$. In particular
\[
(\haf A)^2=\frac1{2\pi}\int_0^{2\pi}F_A(\cos\theta)\,d\theta .
\]
\end{proposition}
\begin{proof}
Let $0<\alpha<1$ and $|y|<1$. Substitute $t=2s-1$, so that $1-ty=(1+y)(1-sw)$ with $w=2y/(1+y)$, and use Euler's integral $\int_0^1s^{\alpha-1}(1-s)^{-\alpha}(1-sw)^{-1}\,ds=B(\alpha,1-\alpha)(1-w)^{-\alpha}$. This gives
\[
\int_{-1}^1(1+t)^{\alpha-1}(1-t)^{-\alpha}\,\frac{dt}{1-ty}=\frac\pi{\sin\pi\alpha}\,(1-y)^{-\alpha}(1+y)^{\alpha-1}.
\]
Take $\alpha=\frac{1+z}2$, so that $\sin\pi\alpha=\cos(\pi z/2)$; then $y=0$ shows that $\rho_z$ is a probability density, and comparing the coefficients of $y^{2k}$ with the definition of $q_k$ in \eqref{eq:theta} gives the moment formula. Next, $\frac{1+t}2(1-u-v)+\frac{1-t}2(1+u-v)=1-v-tu=(1-v)(1-ty)$, and only even powers of $y$ contribute to $[x^V]\,g\,(1-ty)^{-1}$, which proves the formula for $F_A$. Then $\Theta_A=\sum_kU_kq_k=\int F_A\rho_z$ by \eqref{eq:theta}. The last formula is the case $z=0$, where $\rho_0(t)=\big(\pi\sqrt{1-t^2}\big)^{-1}$, with $t=\cos\theta$.
\end{proof}
\begin{corollary}\label{cor:wholeline}
For $A$ as in Theorem~\ref{thm:mix} and $-1\le z\le1$,
\[
q_M(z)\,\per A\ \le\ \Theta_A(z)\ \le\ \per A .
\]
\end{corollary}
\begin{proof}
For $|t|\le1$ the numbers $t^{2k}$ decrease in $k$, so $q_k(z)$ is nonincreasing in $k$ and lies in $[0,1]$ by Proposition~\ref{prop:beta}; at $z=\pm1$ all $q_k$ equal $1$. Use $\Theta_A=\sum_kU_kq_k$ with $U_k\ge0$ and $\sum_kU_k=\per A$.
\end{proof}
So the proofs of Theorems~\ref{thm:main} and~\ref{thm:tnn} show that $F_A$ is an even polynomial of degree at most $2M$ with nonnegative coefficients. Then its average over the unit circle, which is $(\haf A)^2$, is at least $\binom{2M}M4^{-M}$ times its maximum $F_A(1)=\per A$, with equality for $t^{2M}$.

Statement (1) of Theorem~\ref{thm:mix} is Theorems~\ref{thm:main} and~\ref{thm:tnn} again, while the inequality $(\haf A)^2\le\per A$ for nonnegative $A$ is the trivial bound $\Prob(o(\pi)=0)\le1$. Differentiation in $z$ marks odd cycles: $\frac d{dz}a^{1+z}b^{1-z}=a^{1+z}b^{1-z}\log(a/b)$, where $\log(a/b)=\operatorname{artanh}(y)=\sum_{j\text{ odd}}\frac1j\tr(XA)^j$.

\subsection*{Between the two double covers}
Let $\sigma=\begin{pmatrix}0&1\\1&0\end{pmatrix}$. Then $(\haf A)^2=\haf(A\otimes I_2)$ counts perfect matchings of two disjoint copies of the weighted graph, and $\per A=\haf(A\otimes\sigma)$ counts perfect matchings of its bipartite double cover. A perfect matching of either cover projects to a permutation of $V$; even cycles lift to both covers, odd cycles only to the bipartite one. For $-1\le r\le1$ put
\[
H_r(A)=\sum_\pi\prod_iA_{i\pi(i)}\prod_{c}\frac{1+r^{|c|}}2=[x^V]\big(\det(I-XA)\det(I-rXA)\big)^{-1/2},
\]
the product over the cycles $c$ of $\pi$; the two expressions agree by the exponential formula, as in Lemma~\ref{lem:gf}. Thus $H_1=\per A$ and $H_{-1}=(\haf A)^2$, and $H_r(A)$ is the hafnian of the cover $A\otimes\begin{pmatrix}p&q\\q&p\end{pmatrix}$ with $p+q=1$, $q-p=r$. Probabilistically, if each cycle of the weighted random permutation $\pi$ is coloured red with probability $\frac12$ independently and $Y$ is the number of elements on red cycles, then $\E\,r^Y=H_r(A)/\per A$; for $A=J$ the law of $Y$ is the discrete arcsine law $\Prob(Y=j)=\binom{2j}j\binom{4M-2j}{2M-j}4^{-2M}$.
\begin{theorem}\label{thm:covers}
Let $A$ be symmetric of size $2M$ with $\delta_S\ge0$ for all nonempty $S$; for instance $A$ Lorentzian. Then for $-1\le r\le1$,
\[
\frac{H_r(A)}{\per A}\ \ge\ \frac{H_r(J)}{(2M)!}=\sum_{k=0}^M\binom{2k}k4^{-k}\binom{2M}{2k}\Big(\frac{1-r}2\Big)^{2k}\Big(\frac{1+r}2\Big)^{2M-2k}
\]
whenever $\per A>0$, with equality if $A$ has rank one. For $r=-1$ this is Theorem~\ref{thm:main}.
\end{theorem}
\begin{proof}
\emph{Block expansion.} Put $\Delta(x)=\sum_{S\ne\emptyset}\delta_Sx^S$. As in Section~2, $\det(I-XA)=1-\Delta(x)$ and $\det(I-rXA)=1-\Delta(rx)$ with $\Delta(rx)=\sum_Sr^{|S|}\delta_Sx^S$. Only products of the $\delta_Sx^S$ over disjoint sets contribute to $[x^V]$, so we may treat $z_B=\delta_Bx^B$ as independent variables and take multilinear coefficients in them. Since $(1-s)^{-1/2}(1-t)^{-1/2}=\exp\big(\sum_{k\ge1}\frac{s^k+t^k}{2k}\big)$, and the multilinear coefficient of $\prod_{B\in G}z_B$ in $\frac1k(\sum_Bz_B)^k$, resp.\ $\frac1k(\sum_Br^{|B|}z_B)^k$, is $(|G|-1)!$, resp.\ $(|G|-1)!\,r^{s_G}$ with $s_G=\sum_{B\in G}|B|$, when $k=|G|$, the exponential formula gives
\[
H_r(A)=\sum_\beta\Big(\prod_{B\in\beta}\delta_B\Big)\sum_{\tau}\prod_{C}\frac{1+r^{s_C}}2=\sum_\beta|\beta|!\Big(\prod_{B\in\beta}\delta_B\Big)\phi_\beta(r),
\]
where $\beta$ runs over the set partitions of $V$, $\tau$ over the permutations of the blocks of $\beta$, $C$ over the cycles of $\tau$, and $\phi_\beta(r)$ is the average over $\tau$. At $r=1$ this reads $\per A=\sum_\beta|\beta|!\prod_{B\in\beta}\delta_B$.

\emph{The average $\phi_\beta$.} Let the blocks have sizes $m_1,\dots,m_b$. Expanding the product over cycles, $\phi_\beta(r)=\E\,r^{Y_\beta}$, where $\tau$ is uniform, each cycle of $\tau$ is red with probability $\frac12$, and $Y_\beta$ is the total size of the red blocks. Since $\sum_{\tau\in S_m}2^{-c(\tau)}=(\tfrac12)_m=\frac12\cdot\frac32\cdots\big(m-\frac12\big)$, a given set $T$ of blocks is the red set with probability $\frac1{b!}(\frac12)_{|T|}(\frac12)_{b-|T|}=\E\,p^{|T|}(1-p)^{b-|T|}$, where $p$ has the arcsine law $\mathrm{Beta}(\frac12,\frac12)$. Hence $\phi_\beta(r)=\E_p\prod_{i=1}^b(1-p+p\,r^{m_i})$. Put $q=1-2p$; then $q$ is symmetric on $[-1,1]$ with $\E q^{2k}=\binom{2k}k4^{-k}$, and $1-p+pr^{m_i}=a_i+qb_i$ with $a_i=\frac{1+r^{m_i}}2$, $b_i=\frac{1-r^{m_i}}2\in[0,1]$. Expanding the product and using that odd moments of $q$ vanish,
\[
\phi_\beta(r)=\E\,c(N_\beta),\qquad N_\beta=\sum_{i=1}^b\zeta_i,\qquad c(n)=\begin{cases}\binom{n}{n/2}2^{-n}&n\text{ even},\\0&n\text{ odd},\end{cases}
\]
with independent $\zeta_i\sim\mathrm{Bernoulli}(b_i)$.

\emph{Merging blocks.} If two blocks $i,j$ are replaced by one block of size $m_i+m_j$, its parameter is $\frac{1-r^{m_i}r^{m_j}}2=\Prob(\zeta_i+\zeta_j\text{ odd})$, so the new variable can be taken to be $\zeta_i+\zeta_j\bmod2$. Then $N$ becomes $N-2\zeta_i\zeta_j$, which has the same parity and is not larger. Since $c$ vanishes on odd numbers and decreases on even ones, $\phi_\beta(r)$ does not decrease. Every set partition arises from the partition into singletons by merging, so $\phi_\beta(r)\ge\E\,c\big(\mathrm{Bin}(2M,\frac{1-r}2)\big)$, which is the right-hand side of the theorem.

\emph{Conclusion.} Since all $\delta_B\ge0$, the block expansion gives $H_r(A)\ge\E\,c(\mathrm{Bin}(2M,\frac{1-r}2))\per A$. For $A=J$ (and for any rank-one $A$) only the partition into singletons contributes, which identifies the constant with $H_r(J)/(2M)!$ and gives equality.
\end{proof}
At $r=-1$, $\zeta_i=1$ exactly for the blocks of odd size, $N_\beta$ is the number of odd blocks, and the argument is the proof of Theorem~\ref{thm:main} through the $U_k$. For $0\le r\le1$ every factor $1-p+pr^{m_i}$ is nonnegative and merging increases the product for each $p$, since $(1-p+px)(1-p+py)\le1-p+pxy$ for $x,y\in[-1,1]$, the difference being $p(1-p)(1-x)(1-y)$.

\subsection*{Rank two}
For the all-odd part the constant of Theorem~\ref{thm:odd} can be improved in rank two.
\begin{proposition}\label{prop:rank2odd}
Let $A$ be Lorentzian of size $2M$ and rank at most $2$. Then $\operatorname{odd}(A)\le\per A/c_M$, with equality if $A$ has rank one.
\end{proposition}
\begin{proof}
Write $P_k=1/c_k=\binom{2k}k4^{-k}$. By Proposition~\ref{prop:ab}, $\operatorname{odd}(A)=[x^V]\,a/b=[x^V]\big(\frac{1+y}{1-y}\big)^{1/2}$. As $\big(\frac{1+y}{1-y}\big)^{1/2}=(1+y)(1-y^2)^{-1/2}$ and only even powers of $y$ contribute,
\[
\operatorname{odd}(A)=\sum_{k\ge1}P_k\,[x^V]\,y^{2k},\qquad\per A=[x^V]\,a^2=\sum_{k\ge0}[x^V]\,g\,y^{2k}=\sum_{k\ge0}U_k ,
\]
where $y^{2k}=u^{2k}(1-v)^{-2k}$ and $gy^{2k}=u^{2k}(1-v)^{-2k-1}$; the term $k=0$ of the first sum is $[x^V]1=0$. Every principal submatrix of $A$ of size at least $3$ has rank at most $2$, so $\delta_S=0$ for $|S|\ge3$, and $u=\sum_i\delta_{\{i\}}x_i$, $v=\sum_{i<j}\delta_{\{i,j\}}x_ix_j$. Let $W_k$ be the sum of $\prod\delta_{\{i\}}\prod\delta_{\{i,j\}}$ over the partitions of $V$ into $2k$ singletons $\{i\}$ and $e=M-k$ pairs $\{i,j\}$; then $W_k\ge0$ by Lemma~\ref{lem:sign}, and $[x^V]u^{2k}v^e=(2k)!\,e!\,W_k$, while other powers do not contribute. Taking the coefficient of $v^e$ in $(1-v)^{-2k}$ and $(1-v)^{-2k-1}$,
\begin{gather*}
U_k=\binom{2k+e}e(2k)!\,e!\,W_k=(2k+e)!\,W_k,\\
[x^V]\,y^{2k}=\binom{2k+e-1}e(2k)!\,e!\,W_k=\frac{2k}{2k+e}\,U_k\qquad(k\ge1).
\end{gather*}
So $\operatorname{odd}(A)=\sum_{k\ge1}f_k\,U_k$ with $f_k=P_k\frac{2k}{M+k}$, and it suffices to show $f_k\le P_M$ for $1\le k\le M$. Fix $k$ and let $e=M-k$ grow: at $e=0$ the two sides agree, and when $e$ increases by one the left side is multiplied by $\frac{2k+e}{2k+e+1}$ and $P_{k+e}$ by $\frac{2k+2e+1}{2k+2e+2}$, which is not smaller because $x\mapsto\frac x{x+1}$ is increasing. In rank one all $\delta_{\{i,j\}}$ vanish, so only $U_M$ is nonzero and $\operatorname{odd}(A)=P_M\per A$.
\end{proof}
In the language of Theorem~\ref{thm:mix} this says that the probability that all cycles of $\pi$ are odd is at most $\binom{2M}M4^{-M}$, its value for uniform permutations. We do not know whether $\operatorname{odd}(A)\le\per A/c_M$ holds for all Lorentzian $A$.

\section{Consequences and examples}
\begin{corollary}[A van der Waerden bound for hafnians]\label{cor:vdw}
Let $A$ be a symmetric matrix of size $2M$ with all row sums equal to $2M$, which is Lorentzian or satisfies the hypothesis of Theorem~\ref{thm:tnn}. Then $\haf A\ge(2M-1)!!$, with equality for $A=J$.
\end{corollary}
\begin{proof}
The matrix $A/2M$ is doubly stochastic, so $\per A\ge(2M)!$ by the van der Waerden inequality \cite{Eg,Fa}. By Theorems~\ref{thm:main} and~\ref{thm:tnn}, $(\haf A)^2\ge\per A/c_M\ge(2M)!/c_M=((2M-1)!!)^2$.
\end{proof}
\begin{remark}[Comparison with Gurvits' method]
For Lorentzian $A$ the corollary also follows from Gurvits' capacity inequality \cite{Gur}, because the quadratic form $q(x)=x^{\mathsf T}Ax$ is then real stable: for $y$ with positive entries $y^{\mathsf T}Ay>0$, and as $A$ has at most one positive eigenvalue, $(x^{\mathsf T}Ay)^2\ge(x^{\mathsf T}Ax)(y^{\mathsf T}Ay)$, so $t\mapsto q(x+ty)$ has real zeros. Gurvits' method bounds a single coefficient of $q^M$ below by its capacity, while Theorem~\ref{thm:main} compares two coefficients exactly. In the proof of Theorem~\ref{thm:main} stability enters through $\det(I-XA)$: its zeros in $t$ along $X=tY$ are the reciprocals of the eigenvalues of $Y^{1/2}AY^{1/2}$, and the condition that only one of them is positive is what makes $\det(I-XA)=1-u-v$ with $u,v$ having nonnegative coefficients. For matrices as in Theorem~\ref{thm:tnn}, such as $\big(\operatorname{sech}^2(s_i+s_j)\big)$ scaled to row sums $2M$, $q$ is in general not stable, since $A$ can have up to $M$ positive eigenvalues and a stable quadratic form with nonnegative coefficients has at most one \cite{BH}. Corollary~\ref{cor:vdw} still applies.
\end{remark}

We say that $Y$ approximates a positive number $h$ within a factor $F\ge1$ if $F^{-1}\le h/Y\le F$.
\begin{corollary}[Approximating hafnians]\label{cor:approx}
Let $A$ be a symmetric matrix of size $2M$ with nonnegative rational entries and $\per A\le c_M(\haf A)^2$, for instance a matrix as in Theorem~\ref{thm:main} or Theorem~\ref{thm:tnn}. Then $\haf A$ has a fully polynomial randomized approximation scheme: for $\varepsilon,\eta\in(0,1)$ there is a randomized algorithm, with running time polynomial in the size of $A$, $1/\varepsilon$ and $\log(1/\eta)$, whose output approximates $\haf A$ within a factor $1+\varepsilon$ with probability at least $1-\eta$.
\end{corollary}
\begin{proof}
We may assume $\per A>0$, which can be decided in polynomial time by bipartite matching; then $\haf A>0$. Let $\pi$ be a random permutation with $\Prob(\pi)=w(\pi)/\per A$, where $w(\pi)=\prod_iA_{i\pi(i)}$. Since $(\haf A)^2$ is the weight of the permutations all of whose cycles are even (Lemma~\ref{lem:gf}),
\[
p:=\Prob(\text{all cycles of }\pi\text{ are even})=\frac{(\haf A)^2}{\per A}\ \ge\ \frac1{c_M}\ \ge\ \frac1{\sqrt{\pi(M+\frac12)}} .
\]
The permanent of a nonnegative matrix has a fully polynomial randomized approximation scheme \cite{JSV}. As $\per A=\sum_jA_{1j}\per A^{(1j)}$, where $A^{(1j)}$ is obtained by deleting row $1$ and column $j$, and these matrices are again nonnegative, the scheme yields, by choosing $\pi(1),\pi(2),\dots$ in turn, a sampler whose output has a law within total variation distance $\tau$ of that of $\pi$, in time polynomial in the size of $A$ and $\log(1/\tau)$ \cite{JVV}. Take $\tau=\varepsilon/(8c_M)$, draw $N=\lceil Cc_M\varepsilon^{-2}\log(4/\eta)\rceil$ samples with a suitable absolute constant $C$, and let $\hat p$ be the proportion of them with only even cycles. By the choice of $\tau$ and Chernoff's bound, $\hat p$ approximates $p$ within a factor $1+\varepsilon/2$ with probability at least $1-\eta/2$. Let $\hat P$ approximate $\per A$ within a factor $1+\varepsilon/2$ with probability at least $1-\eta/2$. Then $(\hat p\hat P)^{1/2}$ approximates $\haf A$ within a factor $1+\varepsilon$ with probability at least $1-\eta$.
\end{proof}
The proof only uses that $p$ is at least the reciprocal of a polynomial in $M$. For general nonnegative symmetric $A$ the probability $p$ can be $0$ while $\per A>0$, for instance for two disjoint triangles.
\begin{corollary}[Deterministic approximation]\label{cor:det}
For $A$ as in Corollary~\ref{cor:approx}, $\haf A$ can be approximated in deterministic polynomial time within a factor $(1+\varepsilon)\,2^{M/4}c_M^{1/4}\le(1+\varepsilon)\,2^{M/4}\big(\pi(M+\tfrac12)\big)^{1/8}$, for every fixed $\varepsilon>0$.
\end{corollary}
\begin{proof}
The Bethe permanent $\beta(A)$ satisfies $\beta(A)\le\per A$ \cite{GurB} and $\per A\le2^{M}\beta(A)$ for nonnegative matrices of size $2M$ \cite{AR}, and it can be approximated within a factor $1+\varepsilon$ in deterministic polynomial time \cite{AR}. Since $(\haf A)^2\le\per A\le c_M(\haf A)^2$, we get $\beta(A)/c_M\le(\haf A)^2\le2^M\beta(A)$. So $Y=\big(2^M\beta(A)^2/c_M\big)^{1/4}$ approximates $\haf A$ within a factor $(2^Mc_M)^{1/4}$.
\end{proof}
For comparison, if $A$ is Lorentzian and scaled to have all row sums $2M$, Gurvits' capacity inequality determines the coefficient $M!\haf A$ of $(\frac12x^{\mathsf T}Ax)^M$ only up to the factor $(2M)^{2M}/(2M)!$, which corresponds to a factor of order $e^M$ for $\haf A$ in the sense above. Any better deterministic approximation of the permanent improves Corollary~\ref{cor:det} in the same way: if $\per A$ can be approximated within a factor $F$, the argument above approximates $\haf A$ within $F^{1/2}c_M^{1/4}$. Recent preprints claim such approximations \cite{An,DJ,KLM}; a deterministic $(1+\varepsilon)^{2M}$ approximation of the permanent, as claimed in \cite{DJ}, would give the factor $(1+\varepsilon)^Mc_M^{1/4}$.

For general nonnegative symmetric matrices no approximation of the hafnian within a polynomial factor seems to be known, even with randomization; the best known polynomial-time algorithms achieve a factor $c^M$ \cite{Ba}.
\begin{remark}[Sources of Lorentzian matrices]
By a theorem of Smith \cite{Sm}, a graph has exactly one positive eigenvalue if and only if its non-isolated vertices form a complete multipartite graph. So the Lorentzian $0$--$1$ matrices with zero diagonal and no zero rows are, up to a simultaneous permutation of rows and columns, exactly the matrices $A[d]$ of Section~\ref{sec:multi}, and Corollary~\ref{cor:multi} is Theorem~\ref{thm:main} for these matrices. Equivalently, they are the matrices whose $(i,j)$ entry is $1$ if $\{i,j\}$ is a basis of a given loopless matroid of rank two, and $0$ otherwise. More generally, if $f$ is a Lorentzian polynomial in the sense of Br\"and\'en and Huh \cite{BH}, then its Hessian at any point of the positive orthant is a Lorentzian matrix or zero. Examples are matroid basis generating polynomials and volume polynomials, for which the Hessian consists of mixed volumes $V(K_i,K_j,L,\dots,L)$; here the Lorentzian property is the Alexandrov--Fenchel inequality. Theorem~\ref{thm:main} applies to all of these matrices.
\end{remark}

\subsection*{A lower bound by the determinant}
Corollary~\ref{cor:vdw} is sharp at $J$. At the other end, the matrix $J-I$ of the complete graph, the natural normalization is the determinant: $\delta_V=(-1)^{n-1}\det$ and the permanent and hafnian scale in the same way under $A\mapsto DAD$. In this subsection $A$ has size $n$, $D_n$ is the number of derangements of $n$ elements, and $w(\pi)=\prod_iA_{i\pi(i)}$.
\begin{lemma}\label{lem:diag}
Let $A$ be Lorentzian and let $A^\circ$ be $A$ with its diagonal replaced by $0$. Then $A^\circ$ is Lorentzian or zero, and $\delta_V(A)\le\delta_V(A^\circ)$. If $A$ is Lorentzian with $A_{ii}=A_{jj}=A_{ij}=0$ for some $i\ne j$, then $\det A=0$.
\end{lemma}
\begin{proof}
Let $E=\operatorname{diag}(A_{ii})$ and $A_t=A-tE$, $0\le t\le1$. The entries of $A_t$ are nonnegative and $A_t\preceq A$ has at most one positive eigenvalue; a nonzero symmetric matrix with nonnegative entries has a positive eigenvalue (its spectral radius), so $A_t$ is Lorentzian or zero, and $\delta_S(A_t)\ge0$ by Lemma~\ref{lem:sign}. As $\partial\det A/\partial A_{ii}=\det A_{V\setminus i}$, $\frac d{dt}\delta_V(A_t)=\sum_iA_{ii}\,\delta_{V\setminus i}(A_t)\ge0$. For the second statement, the form $x^{\mathsf T}Ax$ vanishes on the span of $e_i,e_j$; if $\det A\ne0$ it is negative definite on a subspace of dimension $n-1$, which meets that plane.
\end{proof}
\begin{lemma}\label{lem:normal}
Let $A$ be Lorentzian of size $n=m+1\ge3$ with zero diagonal and $A_{in}=1$ for $i\le m$. Let $C$ be the principal submatrix on $\{1,\dots,m\}$, $P=I_m-\frac1mJ_m$ and $\Gamma=-PCP$. Then $\Gamma\succeq0$, $\Gamma\one=0$, $A_{ij}=\frac12(e_i-e_j)^{\mathsf T}\Gamma(e_i-e_j)$ for $i,j\le m$, and $\delta_V(A)=m\,{\det}_\perp\Gamma$, the product of the $m-1$ eigenvalues of $\Gamma$ on $\one^\perp$.
\end{lemma}
\begin{proof}
Let $\one^{\mathsf T}x=0$, $w=(x,0)$ and $e=e_n$, so that $w^{\mathsf T}Aw=x^{\mathsf T}Cx$, $w^{\mathsf T}Ae=0$ and $e^{\mathsf T}Ae=0$. If $w^{\mathsf T}Aw>0$, put $f=e+\varepsilon e_1$; then the Gram determinant of the form on the span of $w,f$ is $2\varepsilon\,w^{\mathsf T}Aw-\varepsilon^2(w^{\mathsf T}Ae_1)^2>0$ for small $\varepsilon>0$, so the form would be positive definite on a plane. Hence $C\preceq0$ on $\one^\perp$, i.e.\ $\Gamma\succeq0$. Since $C_{ii}=0$, $(e_i-e_j)^{\mathsf T}\Gamma(e_i-e_j)=-(e_i-e_j)^{\mathsf T}C(e_i-e_j)=2C_{ij}$. So $C=\frac12(\gamma\one^{\mathsf T}+\one\gamma^{\mathsf T})-\Gamma$ with $\gamma_i=\Gamma_{ii}$; subtracting multiples of the last row and column gives $\det A=\det\begin{pmatrix}-\Gamma&\one\\\one^{\mathsf T}&0\end{pmatrix}$, and in an orthonormal eigenbasis of $\Gamma$ on $\one^\perp$ completed by $\one/\sqrt m$ and $e_n$ this is $(-1)^{m-1}{\det}_\perp\Gamma\cdot(-m)$.
\end{proof}
\begin{theorem}\label{thm:hadamard}
Let $A$ be Lorentzian of size $n\ge2$. Then
\[
\delta_V(A)=(-1)^{n-1}\det A\ \le\ (n-1)\prod_{i<j}A_{ij}^{\,2/(n-1)} .
\]
For $n\ge3$ and $\delta_V(A)>0$, equality holds if and only if $A=D(J-I)D$ with $D$ positive diagonal.
\end{theorem}
\begin{proof}
For $n=2$ this is $A_{12}^2-A_{11}A_{22}\le A_{12}^2$; let $n\ge3$. By Lemma~\ref{lem:diag} we may assume the diagonal is zero, and that all $A_{ij}>0$ for $i\ne j$. Scaling by $D=\operatorname{diag}(1/A_{1n},\dots,1/A_{mn},1)$ multiplies both sides by $\det D^2$, so we may assume $A_{in}=1$. With Lemma~\ref{lem:normal} and $v_{ij}=(e_i-e_j)/\sqrt2$ it remains to show ${\det}_\perp\Gamma\le\prod_{i<j\le m}(v_{ij}^{\mathsf T}\Gamma v_{ij})^{2/m}$ when ${\det}_\perp\Gamma>0$. Since $\sum_{i<j}(e_i-e_j)(e_i-e_j)^{\mathsf T}=mI-J$, we have $\sum_{i<j}\frac2mv_{ij}v_{ij}^{\mathsf T}=P$. For a unit vector $v\perp\one$, concavity of the logarithm gives $\log(v^{\mathsf T}\Gamma v)\ge v^{\mathsf T}(\log\Gamma)v$, with $\log\Gamma$ taken on $\one^\perp$. Hence
\[
\sum_{i<j}\frac2m\log\big(v_{ij}^{\mathsf T}\Gamma v_{ij}\big)\ \ge\ \tr\Big(\log\Gamma\sum_{i<j}\frac2mv_{ij}v_{ij}^{\mathsf T}\Big)=\log{\det}_\perp\Gamma .
\]
Equality forces every $v_{ij}$ into an eigenspace of $\Gamma$, so $\Gamma$ is a multiple of $P$ and $C$ of $J-I$. If the original diagonal was not zero, the inequality of Lemma~\ref{lem:diag} is strict, since $\delta_{V\setminus i}(D(J-I)D)>0$.
\end{proof}
\begin{remark}
For zero diagonal, $A$ is the Gram matrix of null vectors $p_i$ in the forward cone of $\mathbb R^{1,n-1}$, and Theorem~\ref{thm:hadamard} reads $|\det(p_1,\dots,p_n)|\le\sqrt{n-1}\prod_{i<j}\langle p_i,p_j\rangle^{1/(n-1)}$, a Hadamard inequality in Lorentzian signature. In the normal form, $C=(\frac12|y_i-y_j|^2)$ for points $y_1,\dots,y_m$, $A$ is their Cayley--Menger matrix, and the inequality is equivalent to the bound of Korchm\'aros and Veljan \cite{Ko,Ve} for the volume of a simplex in terms of its edge lengths. The argument through the frame of edge vectors $e_i-e_j$ and the concavity of the logarithm is close to the frame inequalities for simplices of Ledford, Rivera-Ayala and Schroeder \cite{LRS}.
\end{remark}
\begin{corollary}\label{cor:detlower}
For every Lorentzian $A$ of size $n\ge2$,
\[
\per A\ \ge\ D_n\prod_{i<j}A_{ij}^{\,2/(n-1)}\ \ge\ \frac{D_n}{n-1}\,\delta_V(A),
\]
and if $n=2M$,
\[
\haf A\ \ge\ (2M-1)!!\prod_{i<j}A_{ij}^{\,1/(n-1)}\ \ge\ (2M-1)!!\sqrt{\frac{\delta_V(A)}{n-1}} .
\]
All four inequalities are equalities for $A=J-I$.
\end{corollary}
\begin{proof}
$\per A$ is at least the sum of $w(\pi)$ over the $D_n$ derangements, and each ordered pair $(i,j)$, $i\ne j$, has $\pi(i)=j$ in $D_n/(n-1)$ of them; by the arithmetic--geometric mean inequality the sum is at least $D_n\prod_{i\ne j}A_{ij}^{1/(n-1)}$. Likewise $\haf A$ is a sum of $(2M-1)!!$ products over perfect matchings, and each pair lies in $(2M-1)!!/(n-1)$ of them. Then apply Theorem~\ref{thm:hadamard}.
\end{proof}
The second bound does not follow from the first and Theorem~\ref{thm:main}, which give only $(\haf A)^2\ge\frac{D_n}{(n-1)c_M}\delta_V(A)$, smaller by a factor of about $e$. With $\capa(A)=\inf_{x>0}x^{\mathsf T}Ax/(x_1\cdots x_n)^{2/n}$, the arithmetic--geometric mean inequality also gives
\[
\delta_V(A)\le(n-1)\prod_{i<j}A_{ij}^{2/(n-1)}\le\frac{\capa(A)^n}{n^n(n-1)^{n-1}},
\]
an upper bound by the capacity that enters Gurvits' lower bound $\haf A\ge(2M-1)!!\,(\capa(A)/n^2)^M$; combining the two loses a factor $(1-\frac1n)^M\to e^{-1/2}$ against Corollary~\ref{cor:detlower}.

\section{Multigraphs with a given degree sequence}\label{sec:multi}
\begin{proof}[Proof of Corollary~\ref{cor:multi}]
Replace each vertex $v$ by $d_v$ points and let $A[d]$ be the matrix of size $2M$ whose entry is $0$ for two points of the same vertex and $1$ otherwise. Counting matchings and permutations by the multigraph they induce gives
\[
\haf A[d]=\Big(\prod_vd_v!\Big)G^*(d),\qquad \per A[d]=\Big(\prod_vd_v!\Big)^2D^*(d).
\]
If only one $d_v$ is nonzero, then $D^*(d)=0$. Otherwise $A[d]=J-\bigoplus_vJ_{d_v}$ is Lorentzian, being nonzero, nonnegative, and $J$ minus a positive semidefinite matrix. Theorem~\ref{thm:main} applies.
\end{proof}

\section{Simple graphs}\label{sec:simple}
For a digraph $Q$ counted by $D(d)$ let $H$ be the graph of its $2$-cycles, $O$ the oriented graph formed by the remaining arcs, $U$ the underlying graph of $O$, and $c_v$ the in-degree of $v$ in $O$, which equals its out-degree. A \emph{transition system} $T$ on $O$ is a choice, at each vertex, of a bijection from incoming to outgoing arcs. It splits $O$ into closed trails.
\subsection{Reduction to strictly graphical sequences}
\begin{proposition}\label{prop:strict}
Let $d$ be graphical, and let $S,T$ be disjoint, not both empty, with equality in \eqref{eq:EG}. Let $R=[n]\setminus(S\cup T)$ and $d'_v=d_v-|S|$ for $v\in R$. Then $d'$ is graphical on $R$ (or $R=\emptyset$), and
\[
\frac{D(d)}{G(d)^2}=\frac{D(d')}{G(d')^2},
\]
where the right side is $1$ if $R=\emptyset$. Repeating this, one reaches either the empty sequence or a strictly graphical sequence $d'$ with $\sum d'_v\le\sum d_v$ and $D(d)/G(d)^2=D(d')/G(d')^2$.
\end{proposition}
\begin{proof}
For a graph with degree sequence $d$, let $e(X,Y)$ be the number of ordered pairs in $X\times Y$ that are edges. Then
\[
\sum_Sd_v-\sum_Td_v=e(S,S)+e(S,R)-e(T,T)-e(T,R)\le|S|(|S|-1)+|S||R| ,
\]
and the right side is $|S|(n-1-|T|)$. So equality in \eqref{eq:EG} means that in every such graph $S$ is complete and completely joined to $R$, while $T$ is independent and has no edges to $R$. What remains is a bipartite graph between $S$ and $T$, with prescribed degrees, and a graph on $R$ with degree sequence $d'$, chosen independently. If $B$ is the number of these bipartite graphs, then $G(d)=B\,G(d')$.

For a digraph counted by $D(d)$, apply the same computation to the number of arcs from $X$ to $Y$ plus the number from $Y$ to $X$, whose sum over $S$ minus $T$ is $2\sum_Sd_v-2\sum_Td_v$. Equality forces all arcs within $S$ and between $S$ and $R$ in both directions, and none within $T$ or between $T$ and $R$. The arcs from $S$ to $T$ and those from $T$ to $S$ form two independent bipartite graphs with the degrees found before, so $D(d)=B^2D(d')$. As $B\ge1$, the claim follows.
\end{proof}
For the results below no strictness is needed; for bounds on $D(d)/G(d)^2$ one may always assume it.

\subsection{A parity formula}
\begin{theorem}\label{thm:parity}
Let $d$ satisfy $D(d)>0$. Choose $Q$ uniformly among the digraphs counted by $D(d)$, and then $T$ uniformly among the transition systems on $O$. Then
\[
\frac{G(d)^2}{D(d)}=\Prob\big(\text{every closed trail of }T\text{ has even length}\big).
\]
\end{theorem}
\begin{proof}
Fix $H$ and $U$. Let $P$ be the number of ordered partitions of the edges of $U$ into red and blue graphs $R,B$, each with degrees $c_v$. Consider triples $(O,T,\chi)$ in which $O$ is a balanced orientation of $U$, all trails of $T$ are even, and $\chi$ colours each trail alternately red and blue. As in \cite[Lemma 9.1]{M1}, these correspond bijectively to triples $((R,B),T',o)$, where $T'$ pairs red with blue edges at each vertex and $o$ orients each resulting closed trail. The bijection preserves the trails. For a system with $t$ trails there are $2^t$ choices of $\chi$ on one side and $2^t$ choices of $o$ on the other. Weighting every triple by $2^{-t}$ gives
\[
\#\{(O,T):\text{all trails even}\}=\#\{((R,B),T')\}=P\prod_vc_v! .
\]
Each $O$ has $\prod_vc_v!$ transition systems, so the sum over $O$ of the probability that a random $T$ on $O$ has only even trails is $P$. Sum over $H$ and $U$: the pairs $(H\cup R,H\cup B)$ run once through all pairs of graphs counted by $G(d)^2$.
\end{proof}
For $d=(1,\dots,1)$ this is the statement that the permutation given by a random derangement has only even cycles. The proof of \eqref{eq:Li} in \cite{Li} bounds the probability below by that of a single Euler tour in each component.

\subsection{An averaged inequality}
\begin{theorem}\label{thm:avg}
For every $d$ for which $M$ is a positive integer,
\[
\sum_eD(d+e,d-e)\ \le\ 2\sqrt M\sum_eG(d+e)\,G(d-e),
\]
where $e$ runs over integer vectors with $\sum_ve_v=0$ and $D(s,t)$ counts loopless digraphs with out-degrees $s$ and in-degrees $t$.
\end{theorem}
\begin{proof}
Classify both sides by the pair $(H,U)$, where $H$ is the set of vertex pairs used twice and $U$ the set used once. Here $2\deg_H+\deg_U=2d$, so $m=|U|=2M-2|H|$ is even and at most $2M$, as $2M$ is even. The left side counts all $2^m$ orientations of $U$. The right side counts the red--blue colourings of $U$ with equally many edges of each colour, of which there are $\binom m{m/2}\ge2^m/\sqrt{2m}\ge2^m/(2\sqrt M)$ if $m\ge2$, and one if $m=0$. Summing over $(H,U)$ proves the claim.
\end{proof}

\subsection{Threshold sequences}
\begin{proposition}
If $G(d)=1$, in particular if $d$ is a threshold sequence, then $D(d)=1$.
\end{proposition}
\begin{proof}
Suppose some $Q$ counted by $D(d)$ has $O\ne\emptyset$; we construct two different graphs with degree sequence $d$. The number of arcs of $O$ is $2M-2|H|$, which is even because $d$ is graphical, so the components of $O$ with an odd number of arcs can be grouped in pairs.

Colour an Euler tour of each nontrivial even component alternately red and blue; then every vertex $v$ of the component is on $c_v$ red and $c_v$ blue edges. For a pair $O_1,O_2$ of odd components choose vertices $a\in O_1$, $c\in O_2$. Colour Euler tours starting at $a$ and at $c$ alternately. The first and last edge of each tour have the same colour, so the red degree is $c_v$ at every vertex except $a$ and $c$, where it exceeds or falls short of $c_v$ by one according to the first colour. As $a$ and $c$ lie in different components of $O$, the pair $ac$ is either in $H$ or carries no arc. In the first case let both tours start with red, and delete $ac$; in the second let both start with blue, and add $ac$. The graph formed by $H$, with these changes, and the red edges is simple and has degree sequence $d$.

If there is a pair of odd components, replacing $a$ by another vertex of $O_1$ gives a graph that differs from the first one in the pair $ac$. If there is none, exchanging the colours in one component gives a different graph. So $G(d)\ge2$, a contradiction. Hence every $Q$ consists of $2$-cycles, and $D(d)=G(d)=1$.
\end{proof}

\subsection{From multigraphs to simple graphs}
Choose a loopless multigraph with degrees $d$ with probability proportional to $\prod1/m_{uv}!$ and let $P_{\mathrm{und}}(d)=G(d)/G^*(d)$ be the probability that it is simple. Let $P_{\mathrm{dir}}(d)=D(d)/D^*(d)$ be the corresponding probability for multidigraphs.
\begin{proposition}\label{prop:transfer}
For every graphical $d$,
\[
\frac{D(d)}{G(d)^2}=\frac{D^*(d)}{G^*(d)^2}\cdot\frac{P_{\mathrm{dir}}(d)}{P_{\mathrm{und}}(d)^2}.
\]
Consequently $D(d)\le c_M\,P_{\mathrm{und}}(d)^{-2}\,G(d)^2$ if $M\ge1$.
\end{proposition}
\begin{proof}
The identity is immediate from the definitions. The bound follows from Corollary~\ref{cor:multi} and $P_{\mathrm{dir}}(d)\le1$.
\end{proof}
\begin{proof}[Proof of Theorem~\ref{thm:second}]
The configuration model with degrees $d$, conditioned on having no loops, gives each loopless multigraph probability proportional to $\prod1/m_{uv}!$. Hence $P_{\mathrm{und}}(d)$ is at least the probability $P(d)$ that the configuration model is simple. By Janson \cite[Theorem 1.1]{Ja}, $\liminf P(d)>0$ along every sequence with $M\to\infty$ and $\sum d_v^2=O(M)$, with no further condition on $d_{\max}$. For each fixed $M$ there are, up to order and zero entries, finitely many graphical $d$, and $P(d)>0$ for each. So $P_{\mathrm{und}}(d)\ge\delta_K>0$ whenever $\sum d_v^2\le KM$. Proposition~\ref{prop:transfer} now gives $D(d)\le \delta_K^{-2}c_M\,G(d)^2$, and $c_M\le\sqrt{3\pi/2}\,\sqrt M$. The constant $\delta_K$, and hence $C_K$, is not explicit. For the last statement, taking complements shows that $G$ and $D$ are unchanged when every $d_v$ is replaced by $n-1-d_v$, which replaces $M$ by $M'$.
\end{proof}

\section*{Acknowledgements}
Claude Sonnet 5.5 (Anthropic), at medium reasoning effort, was used in finding and checking proofs, in numerical experiments, and in writing this paper.

\section*{Statements and declarations}
\emph{Funding.} No funding was received for this work. \emph{Competing interests.} The author has no competing interests. \emph{Data availability.} No data were generated or analysed; the numerical checks mentioned in the text can be reproduced from the descriptions given.

\end{document}